\documentclass[11pt,a4paper,reqno]{amsart}
\usepackage[a4paper,left=36mm,right=36mm,top=27mm,bottom=28mm,includeheadfoot,headsep=14pt]{geometry}
\usepackage{amssymb}
\usepackage[hidelinks]{hyperref}
\hypersetup{pdftitle={Commuting pairs and Harada numbers of finite nilpotent groups},
 pdfauthor={Louai Harouni},pdfsubject={Conjugacy class sizes and character degrees of finite groups}}
\newtheorem{theorem}{Theorem}[section]
\newtheorem{lemma}[theorem]{Lemma}
\newtheorem{proposition}[theorem]{Proposition}
\newtheorem{corollary}[theorem]{Corollary}
\DeclareMathOperator{\Cl}{Cl}
\DeclareMathOperator{\Irr}{Irr}
\DeclareMathOperator{\KL}{D_{KL}}
\newcommand{\Prob}{\mathbb P}
\newcommand{\doi}[1]{\href{https://doi.org/#1}{doi:\nolinkurl{#1}}}
\title[Commuting pairs and Harada numbers]{Commuting pairs and Harada numbers\\ of finite nilpotent groups}
\author[Louai Harouni]{Louai Harouni}
\dedicatory{\normalfont United Arab Emirates University, Al Ain, United Arab Emirates}
\date{}
\begin{document}
\begin{abstract}
Harada's conjecture II asks whether the product of the irreducible complex character degrees of a finite group divides the product of its conjugacy class sizes. We prove that, for a group of order $N$ with $k$ conjugacy classes, the geometric mean of its class sizes is at least $\sqrt{N/k}$, with equality exactly for abelian groups. The proof counts ordered commuting pairs and resolves a class-size inequality proposed by Hida and Kiyota. The character degree-sum formula then gives Harada's conjecture II for all finite nilpotent groups. An entropy identity expresses the two gaps in the product bounds.
\end{abstract}
\maketitle

\section{Introduction}
For a finite group $G$, let $\Cl(G)$ be the set of its conjugacy classes and $\Irr(G)$ the set of its irreducible complex characters. Write $N=|G|$ and $k=k(G)=|\Cl(G)|=|\Irr(G)|$. Following Harada \cite{Harada}, set
\begin{equation}\label{eq:products}
 C(G)=\prod_{K\in\Cl(G)}|K|,\qquad
 D(G)=\prod_{\chi\in\Irr(G)}\chi(1),\qquad h(G)=\frac{C(G)}{D(G)}.
\end{equation}
Each class and each character contributes one factor, even when several factors have the same value. Harada's conjecture~II asserts that $h(G)$ is an integer.

For a $p$-group the conjecture has a useful reformulation. Each factor in~\eqref{eq:products} is a power of $p$, so divisibility is equivalent to the numerical comparison $C(G)\ge D(G)$. The degree-sum formula gives a natural quantity against which to compare the two products. The arithmetic mean of the $k$ squared character degrees is $N/k$. It follows at once that $D(G)\le (N/k)^{k/2}$. The question on the conjugacy-class side is more delicate. The arithmetic mean of the class sizes is also $N/k$, but applying the arithmetic--geometric mean inequality directly to the class sizes gives an \emph{upper} bound on their product. The lower bound requires the way the classes arise in a group.

\begin{theorem}\label{thm:main}
For every finite group $G$ of order $N$ with $k$ conjugacy classes,
\begin{equation}\label{eq:main}
 D(G)\ \le\ (N/k)^{k/2}\ \le\ C(G).
\end{equation}
Equality in either inequality holds exactly when $G$ is abelian. In particular, $h(G)>1$ for every nonabelian finite group.
\end{theorem}

For a nonabelian $p$-group, strictness gives $p\mid h(G)$. More generally, if $G$ is nilpotent, the primes occurring in $h(G)$ are exactly those with a nonabelian Sylow subgroup in $G$ (Corollary~\ref{cor:nil}).

Hida \cite[Remark~4.1 and Proposition~4.2]{Hida} observed that the second inequality in~\eqref{eq:main} suffices for Harada's conjecture~II for $p$-groups, and proved it for $p$-groups with two distinct conjugacy class sizes. Hida and Kiyota \cite[Conjecture~2.1 and Remark~2.3]{HK} formulated the class-size inequality for arbitrary $p$-groups and suggested its validity for all finite groups. Kiyota \cite[Section~5, question~(1)]{Kiyota} asked whether Harada's conjecture~II holds for nilpotent groups. Miyamoto \cite[Theorem~1]{Miyamoto} proved it, together with Chigira's stronger assertion that $|G'|$ divides $h(G)$, for groups of nilpotency class two.

We obtain integrality first for groups of prime-power order and then for finite nilpotent groups by taking the direct product of their Sylow subgroups. The group-theoretic observation used here is that every conjugacy class occurs equally often in either coordinate of an ordered commuting pair. Averaging over these pairs yields the lower bound and its equality case. The same bound can be obtained by applying a theorem of Cambie, Dong and Mazzamurro \cite[Theorem~1]{CDM} to a bipartite graph. Section~\ref{sec:entropy} makes that application explicit and identifies what each inequality measures.

\section{Averages over commuting pairs}\label{sec:pairs}
Write $a(x)=|x^G|$ for the conjugacy class size of $x$ and $C_G(x)$ for its centralizer. Let
\[
 \Omega=\{(x,y)\in G\times G:xy=yx\}.
\]
Pairs are ordered, and the diagonal and pairs containing the identity are included. Choosing a uniform element of $G$ puts mass $|K|/N$ on a class $K$. Choosing the first coordinate of a uniform element of $\Omega$ gives a different weighting.

\begin{lemma}\label{lem:marginal}
For each $K\in\Cl(G)$, exactly $N$ ordered pairs in $\Omega$ have their first coordinate in $K$, and exactly $N$ have their second coordinate in $K$. Consequently $|\Omega|=Nk$. If $(X,Y)$ is uniform on $\Omega$, then
\begin{equation}\label{eq:marginal}
 \Prob(X\in K)=\frac1k,\qquad
 \Prob(X=x)=\frac{1}{k\,a(x)}=\Prob(Y=x).
\end{equation}
\end{lemma}

\begin{proof}
For fixed $x$, the possibilities for $y$ are precisely the $|C_G(x)|$ elements of its centralizer. If $x\in K$, the orbit--stabilizer formula gives $|C_G(x)|=N/|K|$. Summing over $x\in K$ gives $|K|(N/|K|)=N$. The coordinate swap $(x,y)\mapsto(y,x)$ preserves $\Omega$, so the second count is the same. Summing the first count over the $k$ classes gives $Nk$. Division by $Nk$ gives both probabilities.
\end{proof}

The ordinary commuting probability of two independent uniform elements of $G$ is therefore $|\Omega|/N^2=k/N$. Under the distribution in~\eqref{eq:marginal}, a single coordinate can instead be sampled by choosing one of the $k$ classes uniformly and then choosing an element uniformly within it. This explains the reciprocal class-size weight in the following estimate.

\begin{proposition}\label{prop:chain}
For every finite group $G$,
\begin{equation}\label{eq:chain}
 C(G)^{-2/k}\ \le\ M(G)\ \le\ \frac{k}{N},
 \qquad M(G)=\frac{1}{Nk}\sum_{(x,y)\in\Omega}\frac{1}{a(x)a(y)}.
\end{equation}
Both comparisons are strict if $G$ is nonabelian.
\end{proposition}

\begin{proof}
By Lemma~\ref{lem:marginal}, the value $|K|$ occurs $N$ times as $a(x)$ when $(x,y)$ runs over $\Omega$, counted separately for each class $K$. The same count applies to $a(y)$. Thus
\[
 \prod_{(x,y)\in\Omega}\frac1{a(x)a(y)}
 =\prod_{K\in\Cl(G)}|K|^{-2N}=C(G)^{-2N}.
\]
Taking the $Nk$-th root gives the leftmost term of~\eqref{eq:chain}. The arithmetic mean of the same positive numbers is $M(G)$, which proves the first inequality.

For the second inequality, extend the sum to all of $G\times G$. The summand factors, and summing $1/a(x)$ over a class gives $|K|/|K|=1$. Hence
\[
 M(G)\le\frac1{Nk}\left(\sum_{x\in G}\frac1{a(x)}\right)^2
       =\frac{k^2}{Nk}=\frac{k}{N}.
\]
If $x$ is noncentral, the two pairs $(1,1)$ and $(1,x)$ in $\Omega$ have respective weights $1$ and $1/a(x)<1$. Their presence makes the arithmetic--geometric mean inequality strict. A noncommuting pair contributes a positive summand on $G\times G$ and is omitted from $\Omega$, making the upper bound strict. In an abelian group all weights are one.
\end{proof}

\begin{proof}[Proof of Theorem~\ref{thm:main}]
All quantities in~\eqref{eq:chain} are positive. Taking reciprocals reverses the comparison of its endpoints and gives $C(G)^{2/k}\ge N/k$. This proves the class-size bound, including strictness. On the character side, the decomposition of the regular character gives $\sum_{\chi\in\Irr(G)}\chi(1)^2=N$ \cite[Ch.~2]{Isaacs}. Consequently
\[
 D(G)^{2/k}
 =\left(\prod_{\chi\in\Irr(G)}\chi(1)^2\right)^{1/k}
 \le \frac1k\sum_{\chi\in\Irr(G)}\chi(1)^2=\frac Nk .
\]
Equality requires all degrees to coincide. The trivial character has degree one, so equality implies $N=k$. Then every conjugacy class is a singleton and $G$ is abelian. Conversely, an abelian group has $N=k$ and both products equal one.
\end{proof}

The middle term in~\eqref{eq:chain} also gives a quantitative version of the class-size bound. Choose $U_1,U_2$ independently by first choosing a class uniformly and then choosing an element uniformly in that class. Put
\[
 q(G)=\Prob(U_1U_2=U_2U_1).
\]
The law of each $U_i$ is the marginal law in~\eqref{eq:marginal}. The two choices defining $q(G)$ are independent. The value $M(G)$ uses a pair $(X,Y)$ sampled jointly from the set of commuting pairs.

\begin{corollary}\label{cor:weighted}
For every finite group $G$,
\begin{equation}\label{eq:weighted}
 M(G)=\frac{k}{N}\,q(G),\qquad
 C(G)^{2/k}\ge\frac{N}{k\,q(G)},\qquad
 h(G)\ge q(G)^{-k/2}.
\end{equation}
\end{corollary}
\begin{proof}
An ordered pair $(x,y)$ has probability $1/(k^2a(x)a(y))$ under the independent sampling rule. Summation over $\Omega$ gives $q(G)=(N/k)M(G)$. Since $q(G)>0$, substitution in the left inequality of~\eqref{eq:chain} and inversion give the bound on $C(G)^{2/k}$. The degree bound $D(G)^{2/k}\le N/k$ gives the bound on $h(G)$.
\end{proof}

Each ordered pair of classes has probability $1/k^2$. The example in Section~\ref{sec:example} uses this observation to compute $q(G)$ by hand.

\section{Divisibility for nilpotent groups}\label{sec:nilpotent}
\begin{corollary}\label{cor:p}
If $P$ is a finite $p$-group, then $h(P)=p^{e(P)}$ for an integer $e(P)\ge0$. Moreover, $e(P)>0$ exactly when $P$ is nonabelian.
\end{corollary}
\begin{proof}
Every class size is an index of a subgroup of $P$. Every irreducible character degree divides $|P|$ \cite[Ch.~3]{Isaacs}. Thus $C(P)=p^a$ and $D(P)=p^b$ for nonnegative integers $a,b$. Theorem~\ref{thm:main} gives $a\ge b$, with $a>b$ for a nonabelian $P$. Taking $e(P)=a-b$ proves the assertion.
\end{proof}

For a nonabelian group whose order has several prime divisors, the conclusion $h(G)>1$ controls the ratio as a real number. Integrality requires $v_p(C(G))\ge v_p(D(G))$ for each prime $p$. Here $v_p$ denotes the exponent of $p$ in a positive rational number. In a finite nilpotent group the Sylow subgroups give precisely the decomposition needed to control these exponents.

\begin{proposition}\label{prop:direct}
For finite groups $A$ and $B$,
\begin{equation}\label{eq:direct}
 h(A\times B)=h(A)^{k(B)}h(B)^{k(A)}.
\end{equation}
\end{proposition}
\begin{proof}
The conjugacy classes of $A\times B$ are the sets $K\times L$, where $K\in\Cl(A)$ and $L\in\Cl(B)$. Their sizes are $|K|\,|L|$. In the product of these sizes, each $|K|$ occurs $k(B)$ times and each $|L|$ occurs $k(A)$ times. Thus $C(A\times B)=C(A)^{k(B)}C(B)^{k(A)}$. The irreducible characters of $A\times B$ are the external tensor products of irreducible characters of $A$ and $B$ \cite[Theorem~4.21]{Isaacs}. Their degrees multiply, giving the identical formula for $D$. Division proves~\eqref{eq:direct}.
\end{proof}

\begin{corollary}\label{cor:nil}
Let $G$ be finite and nilpotent. For each $p\mid |G|$, let $P_p$ be its Sylow $p$-subgroup. Then
\begin{equation}\label{eq:nil}
 h(G)=\prod_{p\mid |G|}p^{\,e(P_p)\,k(G)/k(P_p)} .
\end{equation}
In particular, $h(G)$ is an integer, and its prime divisors are exactly the primes $p$ for which $P_p$ is nonabelian.
\end{corollary}
\begin{proof}
Write $G$ as the direct product of its Sylow subgroups. Upon iterating~\eqref{eq:direct}, the exponent of the factor $h(P_p)$ is the product of $k(P_q)$ over $q\ne p$. Since conjugacy class counts multiply, this product is $k(G)/k(P_p)$. Apply Corollary~\ref{cor:p} to each factor. The empty product for the trivial group equals one.
\end{proof}

\section{The bipartite graph of commuting pairs}\label{sec:entropy}
Take two distinct copies of $G$. Join $x$ on the left to $y$ on the right when $xy=yx$. Each edge corresponds to one element of $\Omega$, including the edge joining the two copies of $x$. The graph has $m=Nk$ edges. Each copy of $x$ has degree $d(x)=|C_G(x)|=N/a(x)$, and the identity on either side is adjacent to every vertex on the other.

For a finite simple bipartite graph with $m>0$ edges and no isolated vertices, Cambie, Dong and Mazzamurro \cite[Theorem~1]{CDM} proved
\[
 \sum_v d(v)\log d(v)\le m\log m .
\]
Equality holds precisely for a complete bipartite graph. Here and below the logarithms are natural. In our graph the contribution to the sum from the vertices of a class $K$ on one side is $N\log(N/|K|)$. Substitution gives
\[
 2N\bigl(k\log N-\log C(G)\bigr)\le Nk\log(Nk).
\]
Rearranging yields $C(G)^{2/k}\ge N/k$. Completeness here means that every ordered pair of elements commutes. Thus the equality statement of the graph theorem also gives the group-theoretic equality case.

The edge distribution gives a second description in which both bounds in~\eqref{eq:main} appear in one identity. For a finite random variable $W$ with probabilities $p_w$, write $H(W)=-\sum_w p_w\log p_w$ for its entropy, with $0\log0=0$. For $(X,Y)$ uniform on $\Omega$, set $I(X;Y)=H(X)+H(Y)-H(X,Y)$. This mutual information is nonnegative, with equality precisely for independent coordinates \cite[Ch.~2]{CT}. On $\Irr(G)$, let $U(\chi)=1/k$ and $\pi(\chi)=\chi(1)^2/N$. The latter is the Plancherel probability measure by the degree-sum formula.

\begin{proposition}\label{prop:info}
With these distributions,
\begin{equation}\label{eq:info}
 \frac{2}{k}\log h(G)=I(X;Y)+\KL(U\Vert\pi),
 \qquad
 \KL(U\Vert\pi)=\sum_{\chi\in\Irr(G)} U(\chi)\log\frac{U(\chi)}{\pi(\chi)}.
\end{equation}
\end{proposition}
\begin{proof}
The joint law is uniform on $Nk$ pairs, so $H(X,Y)=\log(Nk)$. By~\eqref{eq:marginal}, each class has marginal mass $1/k$, shared equally by its elements. Grouping the terms of its entropy by class gives
\[
 H(X)=H(Y)=\frac1k\sum_{K\in\Cl(G)}\log(k|K|)
              =\log k+\frac1k\log C(G).
\]
Thus $I(X;Y)=(2/k)\log C(G)-\log(N/k)$. On the character side, substitution of the two probabilities gives
\[
 \KL(U\Vert\pi)=\frac1k\sum_{\chi\in\Irr(G)}
                    \log\frac{N}{k\chi(1)^2}
                =\log(N/k)-\frac2k\log D(G).
\]
Adding these expressions proves~\eqref{eq:info}.
\end{proof}

The terms on the right vanish for different reasons. The first vanishes when the two coordinates of a uniform commuting pair are independent. Both marginals have full support, so independence forces every pair to occur. The second vanishes when uniform and Plancherel measure agree, which forces all character degrees to equal the degree of the trivial character. Either condition is therefore equivalent to $G$ being abelian.

\section{A worked example}\label{sec:example}
Let $G=D_8=\langle r,s\mid r^4=s^2=1,\ srs^{-1}=r^{-1}\rangle$, the dihedral group of order eight. Its center is $\{1,r^2\}$. Its three noncentral classes are
\[
 \{r,r^3\},\qquad \{s,r^2s\},\qquad \{rs,r^3s\}.
\]
The centralizers of their representatives have order four. Thus each noncentral class accounts for $2\cdot4=8$ ordered commuting pairs in the first coordinate, exactly as does each singleton central class. There are $5\cdot8=40$ ordered commuting pairs in total.

The commutator subgroup is $\langle r^2\rangle$, so $G$ has four linear characters. The degree-sum formula leaves one irreducible character of degree two. Thus $C(G)=8$, $D(G)=2$, and $h(G)=4$, as in \cite[Example~1.2]{HK}. Both comparisons in~\eqref{eq:main} can now be read numerically as $2<(8/5)^{5/2}<8$.

One can also recover the middle term in~\eqref{eq:chain} without listing all forty pairs. For two classes $K,L$, their contribution to $NkM(G)$ is the fraction of the pairs in $K\times L$ that commute. All pairs commute when either class is central. The same holds within each of the three noncentral classes, since its elements differ by a central factor. Two elements from distinct noncentral classes never commute: the centralizer of either element consists of the center together with its own class. 

In the order $1,r^2,r,s,rs$ of the class representatives, the fractions of commuting pairs form the matrix
\[
 \begin{pmatrix}
 1&1&1&1&1\\
 1&1&1&1&1\\
 1&1&1&0&0\\
 1&1&0&1&0\\
 1&1&0&0&1
 \end{pmatrix}.
\]
The six zero entries are the ordered pairs of distinct noncentral classes. Averaging all entries gives $q(D_8)=19/25$. Since $k/N=5/8$, Corollary~\ref{cor:weighted} gives $M(D_8)=(5/8)(19/25)=19/40$. In particular,
\[
 8^{-2/5}<\frac{19}{40}<\frac58.
\]
Finally, adjoining a cyclic group $C_3$ gives a nilpotent group of order $24$. Equation~\eqref{eq:direct} gives $h(D_8\times C_3)=4^3=64$. This illustrates Corollary~\ref{cor:nil}: although $3$ divides the group order, the Sylow $3$-subgroup contributes no factor of $3$ to the Harada number.

\end{document}